\documentclass[a4paper, 12pt, reqno]{amsart}

\usepackage[english]{babel}
\usepackage[all]{xy}

\usepackage{amsfonts, amsmath, amssymb, amsthm}
\usepackage[shortlabels]{enumitem}
\setlist[enumerate]{label=\normalfont{(\arabic*)}}
\usepackage[colorlinks=true, linkcolor=blue, citecolor=blue]{hyperref}
\usepackage{tikz-cd}
\usepackage{subdepth} 

\usepackage{xifthen}

\advance\hoffset-20mm
\advance\textwidth40mm

\newcommand{\bb}{\mathbb}

\newcommand{\Ga}{\bb{G}_\mathrm{a}}

\newcommand{\insertText}[2][]{%
    \ifthenelse{\isempty{#1}}{%
        \quad \text{#2} \quad%
    }{%
        #1 \text{#2} #1%
    }%
}

\newcommand{\KK}{
    \mathbb{K}
}

\newcommand{\A}{
    \mathbb{A}
}

\newcommand{\ML}{
    \mathrm{ML}
}

\newcommand{\flex}{
    \mathrm{flex}
}

\newcommand{\Aut}{
    \mathrm{Aut}
}
\newcommand{\SAut}{
    \mathrm{SAut}
}
\newcommand{\restrict}[2]{
    \left.
    \kern-\nulldelimiterspace{#1}
    \right|_{#2}
}

\newtheorem{counter}{}[section]

\theoremstyle{definition}

\newtheorem{ex}[counter]{Example}

\theoremstyle{plain}
\newtheorem{cor}[counter]{Corollary}
\newtheorem{lemm}[counter]{Lemma}
\newtheorem{prop}[counter]{Proposition}
\newtheorem{theor}[counter]{Theorem}

\theoremstyle{remark}

\begin{document}


\date{}
\title{Flexibility of products of affine varieties}

\author[]{Sergei Gaifullin}
\address{HSE University, Faculty of Computer Science, Pokrovsky Boulevard 11, Moscow, 109028, Russia,
\linebreak
Lomonosov Moscow State University, Leninskie gory, 1, Moscow, 119991, Russia}
\email{sgayf@yandex.ru}

\author[]{Ananya Pal}
\address{HSE University, Faculty of Computer Science, Pokrovsky Boulevard 11, Moscow, 109028, Russia}
\email{apal@hse.ru}

\author[]{Alexander Perepechko}
\address{HSE University, Faculty of Computer Science, Pokrovsky Boulevard 11, Moscow, 109028, Russia}
\email{aperepechko@hse.ru}

\thanks{The research was supported by the Russian Science Foundation, grant No. 25-21-00277. }



\begin{abstract}
We investigate flexibility and generically flexibility of products of affine algebraic varieties. Some sufficient conditions are obtained. As an application we study products of Danielewski surfaces and give an example of non-generically flexible variety with flexible square. 
\end{abstract}

\maketitle

\section{Introduction}

Let $\KK$ be an algebraically closed field of characteristic zero. Consider an affine algebraic variety $X$ over $\KK$. The group of regular automorphisms $\Aut(X)$ is usually not an algebraic group, but one can consider algebraic subgroups in $\Aut(X)$, i.e. subgroups $G\subseteq \Aut(X)$ with a structure of an algebraic group on $G$ such that the action of $G$ on $X$ is an algebraic one. By $\Ga$-subgroup we mean an algebraic subgroup in $\Aut(X)$ isomorphic to the additive group of the ground field $(\KK,+)$. Following~\cite{AFKKZ} we consider the subgroup $\SAut(X)$ of {\it special} automorphisms, i.e. the subgroup generated by all $\Ga$-subgroups.

An affine algebraic variety is called \textit{flexible} if every regular point is flexible, that is, its tangent space is spanned by tangent vectors to $\Ga$-orbits. Let us recall that an action of a group $G$ on a set $S$ is $m$-transitive if for every two $m$-tiuples of distinct points $(a_1,\ldots, a_m)$ and $(b_1,\ldots, b_m)$ there exists an element $g\in G$ such that $g\cdot a_i=b_i$ for all $i$. An action is called {infinitely transitive} if it is $m$-transitive for all positive integers $m$. According to~\cite[Theorem~0.1]{AFKKZ}, for an affine variety $X$ of dimension $\geq 2$, the flexibility of $X$ is equivalent to the transitivity of the $\SAut(X)$-action on the regular locus $X^{\mathrm{reg}}$ and is equivalent to the infinite transitivity of the $\SAut(X)$-action on~$X^{\mathrm{reg}}$. It is natural to consider not only flexible varieties but also {\it generically flexible}, i.e. such varieties $X$ that $\SAut(X)$ acts on $X$ with an open orbit. One more natural class of varieties is the class of flexible in codimension one varieties, i.e. such generically flexible varieties $X$ that $\SAut(X)$ acts on $X$ with an open orbit $\mathcal{O}$ and $\mathrm{codim}_XX\setminus\mathcal{O}\geq 2$. For normal varieties flexibility implies flexibility in codimension one. By definition flexibility in codimension one implies generic flexibility. In~\cite{K} Kovalenko considers examples of Gizatullin surfaces that are flexible in codimension one but not flexible. Till now these are the only known examples of flexible in codimension one but not flexible varieties. In~\cite{G} the first author constructs a seria of examples of a generically flexible variety that is not flexible in codimension one; see also~\cite{N} and \cite{CGS}.

In this paper we are interested in flexibility of direct product of two affine algebraic varieties. It is easy to see that the product of two flexible (generically flexible) varieties is flexible (generically flexible). But it is easy to see that the product can be flexible even if one of the varieties is not flexible. The simpliest example of such a situation is the product of a Danielewski surface $D_n=\{x^ny=f(z)\}$, where $f$ has no multiple roots, and a line. It is well known that $D_n\times \A^1\cong D_1\times \A^1$, see~\cite{Dan}. Since $D_1$ is flexible, the sylinder $D_1\times \A^1$ is flexible. In the same time $D_n$ is not even generically flexible for $n>1$ since the Makar-Limanov invariant of $D_n$ is isomorphic to $\KK[x]$, see~\cite{ML}.  We show that for generically flexibility of the product $X\times Y$ it is sufficient to demand that the cylinders $X\times \A^1$ and $Y\times \A^1$ are generically flexible; see Corollary~\ref{main}. Theorem~\ref{bound} give us some information on the complement to the open orbit. In Section~\ref{vs} we proves some corollaries concerning codimension of the compliment to the open orbit. Also we reprove a resent result by Isaev about sufficient condition of flexibility of the product; see~\ref{I}. 

In Section~\ref{ts} we consider in detail an example of the product of several Danielewski surfaces. We proved that the product $Y=D_{n_1}\times\ldots\times D_{n_k}$ is flexible in codimension one. Moreover, it is flexible in codimension $k-1$, i.e. the set of non-flexible points has codimension at least $k$. It is flexible if at least one of the numbers $n_i$ is equal to 1. If it is not the case we prove (assuming that $f=z^2-1$ for all factors) that either $Y$ is flexible or there are two $\Aut(Y)$-orbits on $Y$. The variety $Y$ is a natural candidate to be a flexible in codimension one but not flexible variety. The question whether $Y$ is flexible remains an intriguing open question.

In Section~\ref{rigidexample} we give an example of a product of two varieties such that each of them is not flexible, but their product is flexible. In~\cite{Dub} introduced a rigid surface $S$ such that $S\times \A^2$ is flexible in codimension one, but the variety $W=S\times \A^1$ is not generically flexible. We note that $S\times \A^2$ is even flexible. Therefore, $W\times W$ is flexible whence $W$ is not generically flexible. 

\subsection*{AI use statement}

Some formulations and initial proof sketches were prepared with the help of ChatGPT Astra 6.2; all were verified and revised by the author, who takes full responsibility for the text.

\section{Geometric construction}\label{vs}

The main geometric idea of this paper is as follows. 
Suppose we have an affine variety $X$ and a nontrivial locally nilpotent derivation on it. It is known that this is equivalent to a cylinder structure on a principal open subset $X_h$; see~\cite[Proposition~3.5]{KPZ}. That is, $X_h\cong Z\times \mathbb{A}^1$ for some affine variety $Z$. Therefore, if we consider the product of two varieties $X$ and $Y$, we obtain $(X\times Y)_h\cong Z\times Y\times \mathbb{A}^1$. Suppose that for some $f\in\KK[Y]$ the open subset $Y_f\times \mathbb{A}^1$ admits other cylinder structures, i.e. $Y_f\times \mathbb{A}^1\cong P\times \mathbb{A}^1$ and generic fibers $\mathbb{A}^1$ do not coincide. Then we obtain LNDs on $Y\times \mathbb{A}^1$, and hence on $X\times Y$. For example, we have this situation if $Y$ is not a rigid factor, i.e. if $Y\times \mathbb{A}^1\cong P\times \mathbb{A}^1$ for some $P\ncong Y$. 

If one has generically flexible $X$ and $Y$, then the product $X\times Y$ is generically flexible. We would like to use the construction above to obtain generically flexible products of varieties that are not both generically flexible.  

Let $p$ be a point on an algebraic variety $V$. Let us denote by $\mathcal{L}_p$ the subspace in the tangent space $\mathrm{T}_pV$ spanned by all tangent vectors to $\Ga$-orbits. In particular, $p$ is flexible if $\mathcal{L}_p=\mathrm{T}_pV$.

Define the open subset $C(X)$ and its closed complement $B(X)$ by
\[
 C(X)=\bigcup_{X_f\simeq Z\times\A^1} X_f,\qquad B(X)=X\setminus C(X),
\]
where $Z$ ranges over affine varieties. An automorphism sends a principal cylinder to a principal cylinder, so both sets are intrinsic.

Suppose the cylinder $X\times\A^1$ is generically flexible. Then the set of flexible points on $X\times\A^1$ has the form $U_X\times \A^1$, where $U_X\subset X$ is a nonempty open subset.

\begin{theor}\label{bound}
Suppose the cylinders $X\times\A^1$ and $Y\times\A^1$ are generically flexible. Then all points in 
\[
 (U_X\times U_Y)\setminus\bigl(B(X)\times B(Y)\bigr)
\]
are flexible. 
\end{theor}
\begin{proof}
Fix $x\in U_X$, $y\in U_Y$. First assume that $x\in C(X)$ and $y\in C(Y)$.   
Then $x\in X_h\cong Z\times \A^1$ for some $h\in\KK[X]$. We have $(X\times Y)_h\cong Z\times Y\times \mathbb{A}^1$. Then for the point 
\[
p=(x,y)\in Z\times U_Y\times \A^1\subseteq Z\times Y\times \A^1
\]
we have $T_p(\{z\}\times Y\times \mathbb{A}^1)\subseteq \mathcal{L}_p$. Hence, $T_p(\{x\}\times Y)\subseteq \mathcal{L}_p$. Similarly, $T_p(X\times \{y\})\subseteq \mathcal{L}_p$. Thus, $\mathrm{T}_p(X\times Y)\subseteq \mathcal{L}_p$, i.e. $p$ is flexible. 

Now suppose $x\in C(X)$ and allow arbitrary $y\in U_Y$. Two nonempty open subsets $U_Y$ and $C(Y)$ of the irreducible variety $Y$ have nonempty intersection. Therefore, there exists $y'\in U_Y\cap C(Y)$. Since $y,y'\in U_Y$, we can take $(y,s)\in Y\times \A^1$ to $(y',s)\in Y\times \A^1$ by an element $\varphi$ of $\SAut(Y\times\A^1)$. We have $\varphi=\xi_1\circ\cdots\circ\xi_m$, where each $\xi_j$ is an element of a $\Ga$-subgroup $\mathcal{H}_j\in\SAut(Y\times \A^1)\subseteq \SAut((X\times Y)_h)$. Since every $\Ga$-action  on $(X\times Y)_h$ can be lifted to a $\Ga$-action on $X\times Y$, we know that $y$ and $y'$ are in the same $\SAut(X\times Y)$-orbit. But the point $(x,y')$ is flexible. Therefore, the point $p=(x,y)$ is flexible.
\end{proof}

The following corollary is straightforward.

\begin{cor}\label{main}
    Suppose the cylinders $X\times \mathbb{A}^1$ and $Y\times \mathbb{A}^1$ are generically flexible. Then $X\times Y$ is generically flexible.
\end{cor}

\begin{ex}
    The variety $D_m\times D_n$ is generically flexible. Indeed, $D_m\times \mathbb{A}^1\cong D_1\times \mathbb{A}^1$ is flexible. Similarly, $D_n\times \mathbb{A}^1$ is flexible. Therefore, $D_m\times D_n$ is generically flexible. 
\end{ex}

\begin{cor}\label{cor:bound}
Under the hypotheses of Theorem~\ref{bound}, write
\[
 a_X=\operatorname{codim}_X(X\setminus U_X),\qquad b_X=\operatorname{codim}_X B(X),
\]
and define $a_Y,b_Y$ likewise. Then
\[
 \operatorname{codim}_{X\times Y}\bigl((X\times Y)\setminus(X\times Y)_{\mathrm{flex}}\bigr)
 \ \ge\ \min\{a_X,a_Y,b_X+b_Y\}.
\]
\end{cor}
\begin{proof}
By Theorem~\ref{bound}, the non-flexible locus is contained inside the union of $(X\setminus U_X)\times Y$, $X\times(Y\setminus U_Y)$ and $B(X)\times B(Y)$. 
\end{proof}

\begin{cor}
    Suppose the cylinders $X\times \mathbb{A}^1$ and $Y\times \mathbb{A}^1$ are flexible in codimension one. Then $X\times Y$ is flexible in codimension one.
\end{cor}
\begin{proof}
    We have $a_X\geq 2$ and $a_Y\geq 2$. Since $b_X, b_Y\geq 1$, we are done. 
\end{proof}

As a corollary we obtain the following recent result by Isaev; see~\cite[Proposition~4.5]{Isaev}.

\begin{cor}\label{I}
 Suppose the variety $X$ is flexible and the cylinder $Y\times \mathbb{A}^1$ is flexible. Then $X\times Y$ is flexible. 
\end{cor}
\begin{proof}
We have $U_X=X^{\mathrm{reg}}$, $U_Y=Y^{\mathrm{reg}}$. Let us prove that $B(X)=X^{\mathrm{sing}}$. Therefore, 
by Theorem~\ref{bound} all points in $X^{\mathrm{reg}}\times Y^{\mathrm{reg}}=(X\times Y)^{\mathrm{reg}}$ are flexible. 
\end{proof}

\begin{ex}
Consider $V=D_1\times D_n$. Since $D_1$ is flexible and $D_n\times \mathbb{A}^1\cong D_1\times \mathbb{A}^1$ is flexible, we have that $V$ is flexible. 
\end{ex}

Let us give a similar result for many factors. 

\begin{theor}\label{rstable}
Let $r\ge1$ and $k\ge r+1$. Suppose each $X_i$ admits a nonzero LND and $X_i\times\A^r$ is generically flexible for every $i$. Then $\prod_{i=1}^k X_i$ is generically flexible.
\end{theor}
\begin{proof}
Fix $i$, and choose a set $J$ of $r$ indices distinct from $i$. For each $j\in J$ choose a nonempty principal cylinder $(X_j)_{f_j}=Z_j\times\A^1$. On the product $M=\prod_{i=1}^k X_i$ put $f=\prod_{j\in J}f_j$. The $r$-cylinder coordinates give
\[
 M_f=Q_i\times(X_i\times\A^r),\qquad
 Q_i=\prod_{j\in J}Z_j\times\prod_{\ell\notin J\cup\{i\}}X_\ell .
\]
The open subset $Q_i\times(X_i\times\A^r)_{\flex}$ is dense in $M$. Extend each LND of the second factor by zero on the first and multiply by a sufficiently large power of $f$. We obtain that at each point $p$ of this open set the global span $\mathcal L_p(M)$ contains the original summand $T_{x_i}X_i$. Repeat for all $i$ and intersect the finitely many dense opens with $M^{\mathrm{reg}}$. Every point of the intersection is flexible.
\end{proof}

\section{Examples}
\subsection{Products of Danielewski surfaces} \label{ts}

As we mentioned in Introduction, if $m>1$, then the Makar-Limanov invariant of $D_m$ is $\KK[x]$, where $\KK[D_m]=\KK[x,y,z]/(x^my-f(z))$. In particular, $D_{m}$ is not generically flexible. We consider the product $D_{m_1}\times \ldots\times D_{m_k}$ and denote coordinates on the $i$-th factor by $x_i, y_i$ and $z_i$. The functions $f_i$ can differ for various~$i$. We are going to prove that this product is generically flexible.

\begin{prop}\label{many}
For $k\ge2$ the product $Y=\prod_{i=1}^k D_{m_i}$ is flexible away from the simultaneous zero locus of all coordinates $x_i$. If some $m_i=1$, then $Y$ is flexible. For all positive exponents $Y\times\A^1$ is flexible.
\end{prop}
\begin{proof}
The cylinder $D_{m_i}\times\A^1\cong D_1\times \A^1$ is flexible.  Also we have $B(D_{m_i})=\mathbb{V}(x_i)$ if $m_i>1$ and $B(D_{m_i})=\varnothing$ if $m_i=1$. Applying Theorem~\ref{bound}, we obtain flexibility away from $B(D_{m_1})\times B(D_{m_k})$. Here $B(D_{m_1})\times B(D_{m_k})=\varnothing$ if there exists $m_i=1$ and $$B(D_{m_1})\times B(D_{m_k})=\mathbb{V}(x_1,\ldots,x_k)$$ otherwise. 
\end{proof}

Let us assume for simplicity that $f_i(z_i)=z_i^2-1$ for all $i$. 

\begin{cor}\label{powerorbits}
For $Y=\prod_{i=1}^k D_{m_i}$, $k\ge2$, either $Y$ is flexible or $\SAut(Y)$ has exactly $2^k+1$ orbits. In the second case these are the complement of $F_k=\mathbb{V}(x_1,\ldots,x_k)$ and its $2^k$ irreducible components. The full automorphism group then has exactly two orbits.
\end{cor}
\begin{proof}
The components are disjoint affine $k$-spaces specified by signs $z_i=\pm 1$. Independent additive actions on $D_{m_i}$ translate all coordinates $y_i$ on each component, and sign changes permute the components transitively. The open flexible orbit contains $Y\setminus F_k$ by Proposition~\ref{many}. If it meets $F_k$, its invariance under all automorphisms puts all components in it. Otherwise $F_k$ is invariant and each additive group preserves its individual components by irreducibility. The translations and sign changes give the asserted orbit counts.
\end{proof}

The question whether $Y$ is flexible remains open. If this is not the case, we obtain an example of non-flexible smooth variety such that the non-flexible locus has codimension at least $k$.

\subsection{A flexible square of a non-generically flexible cylinder}\label{rigidexample}
Since in the previous example we are not able to determine whether the product is flexible, it is natural to give another example of a flexible product of non-generically flexible factors.
 
 We use the rigid surface $S_R$ of Dubouloz~\cite{Dub}, abbreviated to $S$. More precisely, take the complement of a tangent line and conic hyperplane section in a smooth cubic surface as in \cite[Section~3.1]{Dub}. For a concrete model take
\[
 S=\{a^2b-ac^2+b^2+1=0\}\subset\A^3.
\]
Indeed, its projective closure has equation $a^2b-ac^2+db^2+d^3=0$. At $d=0$ the boundary is the line $a=0$ and the smooth conic $ab=c^2$, tangent at $[0:1:0:0]$ in coordinates $[a:b:c:d]$. The projective cubic is smooth: in the affine chart the three affine partial derivatives have no common zero on $S$. At infinity, a singular point would satisfy $b^2=0$, then $a^2=0$ and $c^2=0$ by the other partial derivatives. Rigidity of the complement follows from \cite[Theorem~1.1 and Section~3.1]{Dub}.
It follows that every $\SAut(S\times\A^1)$-orbit is a fibre over $S$ and that $\ML(S\times\A^1)=\KK[S]$. To analyze the square we need a pointwise consequence of the geometry used by Dubouloz. His Theorem~1.1 states flexibility in codimension one for $S\times\A^2$. We give the additional argument for all points below.

Both assertions of the following Lemma are proved in the proof of
\cite[Lemma~2.3]{Dub}.
\begin{lemm}\label{line}
Let $q:E\to Y$ be the total space of a line bundle over a smooth affine variety. Every point above a flexible point of $Y$ is flexible in $E$. Translations by global sections act transitively on each fibre.
\end{lemm}

\begin{prop}
\label{dubfull}
For this surface $S$, the variety $S\times\A^2$ is flexible.
\end{prop}
\begin{proof}
We specify the data used from \cite[Proposition~4.1 and Sections~4.0.2--4.0.4]{Dub}. There is a smooth affine surface $T=S_F$ flexible in codimension one, an algebraic space $C$, and two \'etale locally trivial affine-line bundles $S\to C$ and $T\to C$. In particular, $T\setminus T_{\flex}$ is finite. Consider
\[
 Z=S\times_C T,\qquad p:Z\longrightarrow S,\qquad q:Z\longrightarrow T .
\]
Each projection is a torsor under a line bundle on its base. Both bases are affine, so these torsors have sections by vanishing of first cohomology for quasi-coherent sheaves. Choosing sections gives line bundle structures for both projections. In particular, $Z$ is affine. By Lemma~\ref{line}, all points of $q^{-1}(T_{\flex})$ are flexible.

Fix any $z\in Z$, write $s=p(z)$ and let $c$ be the image of $s$ in $C$. By the defining fibre product, $q$ identifies $p^{-1}(s)$ with $T_c\simeq\A^1$. In particular, its image contains infinitely many points of $T$. Some point $z'$ on this same $p$-fibre therefore projects to $T_{\flex}$. A translation by a section of the line bundle $p$ carries $z$ to $z'$. Flexibility is invariant under automorphisms, so $z$ is flexible. This proves flexibility of $Z$ everywhere.

Write $Z=\operatorname{Tot}_S(M)$. The total space of $M\oplus M^\vee$ is a line bundle over $Z$, namely the pullback of $M^\vee$. It is flexible by Lemma~\ref{line}. Finally, the rank-two splitting theorem applied to this particular affine surface in \cite[Section~4.0.4]{Dub} identifies every rank-two bundle there with its determinant plus a trivial summand. Here the determinant is trivial. Hence the total space in question is isomorphic to $S\times\A^2$.
\end{proof}

\begin{theor}
Let $W=S\times\A^1$. Neither copy of $W$ has a flexible point, whereas $W\times W$ is flexible.
\end{theor}
\begin{proof}
By \cite{ML}, see also~\cite[Theorem~2.24]{F} the variety $W=S\times \A^1$ is semirigid, i.e. all ocally nilpotent derivations are equivalent. Hence, $W$ is not generically flexible. The cylinder $W\times\A^1=S\times\A^2$ is flexible by Proposition~\ref{dubfull}. The factor $W$ is itself a principal cylinder, so Theorem~\ref{bound} applied to $W\times W$ proves flexibility.
\end{proof}

\end{document}